\documentclass[12pt,letterpaper]{article}
\usepackage[margin=1in]{geometry}
\usepackage[T1]{fontenc}
\usepackage{lmodern}
\usepackage{amsmath,amssymb,amsthm,mathtools}
\usepackage{enumitem,microtype,hyperref}
\usepackage{cleveref}
\hypersetup{hidelinks,pdfauthor={},pdftitle={Sharp Cutoff for the Symmetric Exclusion Process under a Single Heat Kernel Bound}}
\numberwithin{equation}{section}
\setlist[enumerate]{leftmargin=2em}
\newtheorem{theorem}{Theorem}[section]
\newtheorem{lemma}[theorem]{Lemma}
\newtheorem{proposition}[theorem]{Proposition}
\newtheorem{corollary}[theorem]{Corollary}
\theoremstyle{remark}
\newtheorem{remark}[theorem]{Remark}
\newcommand{\Om}{\Omega}\newcommand{\E}{\mathbb E}\newcommand{\PP}{\mathbb P}\newcommand{\TV}{\mathrm{TV}}\newcommand{\trel}{\mathrm{t}_{\mathrm{REL}}}\newcommand{\tmix}{\mathrm{t}_{\mathrm{MIX}}}\newcommand{\ip}[2]{\langle #1,#2\rangle}\newcommand{\norm}[1]{\lVert#1\rVert}
\title{Cutoff for the symmetric exclusion process under a single heat kernel bound}
\author{Qiqi Chen}
\date{December 2026}
\begin{document}
\maketitle
\begin{abstract}
	We establish cutoff for the symmetric exclusion process on
	finite networks under a single heat kernel condition on the
	underlying random walk at a fixed positive multiple of its
	relaxation time $\trel$.
	Whenever $k\wedge(N-k)\to\infty$, the process exhibits cutoff
	in both total variation and $\chi^2$-divergence at time
	\[
	\frac{\trel}{2}\log(k\wedge(N-k)),
	\]
	with a mixing window of order $\trel$.
	Our results strengthen those of Hermon, Kozma, and Salez
	by weakening the heat kernel assumption and removing
	restrictions on the relative growth rates of $k$ and $N-k$.
	The proof combines a Wilson-type eigenfunction argument
	with factorial bounds on harmonic projections and spectral
	lower bounds on harmonic subspaces.
\end{abstract}

\section{Introduction}

\subsection{Preliminaries}

Let $\mathrm{P}$ be an irreducible symmetric stochastic
matrix on $[N]:=\{1,\ldots,N\}$, with $N\geq 2$.
For $1\leq k<N$, the exclusion process with rates
$\mathrm{P}$ describes the evolution of $k$
indistinguishable particles on $[N]$, with at most
one particle per site. Each particle attempts to jump
from $x$ to $y$ at rate $\mathrm{P}(x,y)$, and the
jump is suppressed if $y$ is already occupied.
More formally, this is a continuous-time Markov
process $(\mathcal S_t)_{t\geq 0}$ on
\[
\Omega_k:=\{A\subseteq[N]:|A|=k\},
\]
with generator
\begin{equation}\label{eq:prelim-generator}
	(\mathcal L_{\mathrm{P},k}f)(A)
	:=
	\sum_{x\in A}\sum_{y\notin A}\mathrm{P}(x,y)
	\bigl[f((A\setminus\{x\})\cup\{y\})-f(A)\bigr].
\end{equation}
The irreducibility and symmetry of $\mathrm{P}$
ensure that the process is irreducible and reversible
with respect to the uniform law
\[
\forall A\in\Omega_k,\qquad
\pi_k(A):=\binom{N}{k}^{-1}.
\]
In particular, $\pi_k$ is the unique stationary law
and $\mathcal L_{\mathrm{P},k}$ is self-adjoint on
$L^2(\Omega_k)$.

A useful feature of the exclusion process is that
its single-site marginals satisfy a closed system
of equations. Indeed, writing
$\eta_x(A):=\mathbf 1_{\{x\in A\}}$, we deduce from
\eqref{eq:prelim-generator} and the symmetry of
$\mathrm{P}$ that
\[
(\mathcal L_{\mathrm{P},k}\eta_x)(A)
=
\sum_{y\in[N]}\mathrm{P}(x,y)
\bigl(\eta_y(A)-\eta_x(A)\bigr).
\]
Thus, for any initial configuration $A_0\in\Omega_k$,
the mean occupation profile
$r_t(x):=\mathbb P_{A_0}(x\in\mathcal S_t)$
satisfies the discrete heat equation
\[
\frac{d}{dt}r_t=(\mathrm{P}-\mathrm{I})r_t,
\qquad r_0=\mathbf 1_{A_0}.
\]
Letting
\[
\mathrm{P}_t
:=e^{t(\mathrm{P}-\mathrm{I})}
=e^{-t}\sum_{j=0}^{\infty}
\frac{t^j}{j!}\mathrm{P}^j
\]
denote the Markov semi-group generated by
$\mathrm{P}-\mathrm{I}$, we obtain
\begin{equation}\label{eq:prelim-marginal}
	r_t(x)=\sum_{a\in A_0}\mathrm{P}_t(x,a),\qquad \forall x\in[N].
\end{equation}

Let
\[
1=\lambda_1(\mathrm{P})
>\lambda_2(\mathrm{P})
\geq\cdots\geq\lambda_N(\mathrm{P})
\]
denote the eigenvalues of $\mathrm{P}$.
The spectral gap and relaxation time of the
underlying one-particle dynamics are given by
\[
\gamma(\mathrm{P}):=1-\lambda_2(\mathrm{P}),
\qquad
\trel(\mathrm{P}):=\frac{1}{\gamma(\mathrm{P})}.
\]
For future use, we introduce the quantity
\[
\forall u>0,\qquad
M_u(\mathrm{P})
:=N\max_{x\in[N]}
\mathrm{P}_{u\trel(\mathrm{P})}(x,x),
\]
which compares the maximal return probability
at time $u\trel(\mathrm{P})$ with its equilibrium
value $1/N$.

Convergence to equilibrium is measured in terms of
total variation and $\chi^2$-divergence.
Recall that the total-variation distance between
two probability measures $\mu$ and $\nu$ on
$\Omega_k$ is given by
\[
d_{\mathrm{TV}}(\mu,\nu)
:=\frac12\sum_{A\in\Omega_k}|\mu(A)-\nu(A)|.
\]
Let $\mu_t:=\mathcal L_{A_0}(\mathcal S_t)$ denote
the law of the process started from $A_0\in\Omega_k$.
The worst-case distance to equilibrium and the
corresponding mixing time are then defined by
\[
d_k(t):=\max_{A_0\in\Omega_k}
d_{\mathrm{TV}}(\mu_t,\pi_k),
\qquad
\tmix(\varepsilon)
:=\inf\{t\geq 0:d_k(t)\leq\varepsilon\},
\]
where $\varepsilon\in(0,1)$.

Similarly, the $\chi^2$-divergence of a probability
measure $\mu$ with respect to $\pi_k$ is given by
\[
\chi^2(\mu\|\pi_k)
:=\sum_{A\in\Omega_k}
\frac{(\mu(A)-\pi_k(A))^2}{\pi_k(A)}
=\norm{F-1}_{L^2(\Omega_k,\pi_k)}^2,
\qquad F:=\frac{d\mu}{d\pi_k}.
\]
The corresponding worst-case divergence and
mixing time are defined by
\[
d_{\chi^2,k}(t)
:=\max_{A_0\in\Omega_k}
\chi^2(\mu_t\|\pi_k),
\qquad
\tmix^{\chi^2}(\varepsilon)
:=\inf\{t\geq 0:d_{\chi^2,k}(t)\leq\varepsilon\},
\]
where $\varepsilon>0$.
 
\subsection{Results}

Our main result concerns the symmetric exclusion process without
a restriction on the limiting particle density. Put
\[
m:=k\wedge(N-k).
\]

\begin{theorem}\label{thm:main}
Let $(N,k,\mathrm{P})=(N_n,k_n,\mathrm{P}_n)$ be a sequence of triples indexed by $n\in\mathbb N$,
where $N\ge2$, $1\le k<N$ are integers and $\mathrm{P}$ is an irreducible symmetric stochastic matrix on $[N]$.
Assume that
\begin{enumerate}[label=(\roman*)]
\item $m=k\wedge(N-k)\xrightarrow[n\to\infty]{}\infty$;
\item there exists a fixed $u_0>0$ such that
\end{enumerate}
\begin{equation}\label{eq:assumption}
\limsup_{n\to\infty}M_{u_0}(\mathrm{P})<\infty.
\end{equation}
Then, for every fixed $\varepsilon\in(0,1)$,
\begin{equation}\label{eq:main}
\lim_{n\to\infty}\frac{\tmix(\varepsilon)}{\trel(\mathrm{P})\log m}=\frac12.
\end{equation}
More precisely, if $M_{u_0}(\mathrm{P})\le C$ for some constant
$C\ge 1$ and all sufficiently large $n$, then, for every fixed
$\varepsilon\in(0,1)$,
\begin{equation}\label{eq:window}
	\tmix(\varepsilon)=\frac{\trel(\mathrm{P})}{2}\log m+
	O_{\varepsilon,u_0,C}\bigl(\trel(\mathrm{P})\bigr).
\end{equation}
Here the implicit constant depends only on $\varepsilon$, $u_0$, and $C$.
\end{theorem}

Under the same hypotheses as in Theorem~\ref{thm:main},
we obtain the same mixing time asymptotics for
$\chi^2$-divergence.
 
\begin{theorem}[$\chi^2$-cutoff]\label{thm:chi-cutoff}
	Under the hypotheses of Theorem~\ref{thm:main},
	for every fixed $\varepsilon>0$, we have 
	\[
	\lim_{n\to\infty}
	\frac{\tmix^{\chi^2}(\varepsilon)}
	{\trel(\mathrm{P})\log m}
	=\frac12.
	\]
	More precisely, if $M_{u_0}(\mathrm{P})\le C$
	for some fixed $C\ge1$ and all sufficiently large $n$,
	then
	\[
	\tmix^{\chi^2}(\varepsilon)
	=\frac{\trel(\mathrm{P})}{2}\log m
	+O_{\varepsilon,u_0,C}(\trel(\mathrm{P})).
	\]
\end{theorem}
Theorems~\ref{thm:main} and~\ref{thm:chi-cutoff}
show that the mixing windows in both total variation
and $\chi^2$-divergence are at most of order
$\trel(\mathrm{P})$.
The following corollary shows that this order is sharp
in both cases.
\begin{corollary}[Mixing window]\label{cor:mixing-window}
	Under the hypotheses of Theorem~\ref{thm:main}, if
	$M_{u_0}(\mathrm{P})\le C$ for some fixed $C\ge1$
	and all sufficiently large $n$, then, for every
	fixed $\varepsilon\in(0,1/2)$,
	\[
	\tmix(\varepsilon)-\tmix(1-\varepsilon)
	\asymp_{\varepsilon,u_0,C}\trel(\mathrm{P})
	\]
	and
	\[
	\tmix^{\chi^2}(\varepsilon)
	-\tmix^{\chi^2}(1/\varepsilon)
	\asymp_{\varepsilon,u_0,C}\trel(\mathrm{P}).
	\]
\end{corollary}

\begin{remark}
	The heat kernel condition imposed in our theorem is a sufficient condition for the occurrence of cutoff in the exclusion process, but it is not a necessary one. The complete-graph exclusion process provides an example of this phenomenon \cite{ll}; the complete-graph kernel
	$\mathrm{P}(x,y)=1/N$ has
	\[
	M_u(\mathrm{P})=1+(N-1)e^{-u}\longrightarrow\infty.
	\]
\end{remark}
\begin{remark}
	Compared with \cite[Theorem~1]{hks}, our assumptions
	are weaker in two respects.
	First, we only require $m\to\infty$, which implies
	$N\to\infty$ since $N\ge2m$, whereas
	\cite[Theorem~1]{hks} assumes
	$\log k/\log(N-k)\to1$, or equivalently,
	$\log m\sim\log N$.
	In particular, our results apply when $k\to\infty$
	and $k/N\to0$, including $k=N^{\alpha+o(1)}$
	for any fixed $\alpha\in(0,1)$.
	By particle-hole symmetry, they also apply when
	$N-k\to\infty$ and $(N-k)/N\to0$.
	
	Second, we only require $M_{u_0}(\mathrm{P})$ to be
	uniformly bounded for some fixed $u_0>0$, rather than
	requiring this for every fixed $u>0$.
	Let $\mathrm{K}(x,y):=1/N$.
	By the positive semidefiniteness of
	$\mathrm{P}_{u\trel(\mathrm{P})}-\mathrm{K}$, we have
	\begin{equation}\label{eq:heat-decay}
		\begin{aligned}
			\max_{x,y\in[N]}
			\left|N\mathrm{P}_{u\trel(\mathrm{P})}(x,y)-1\right|
			&=M_u(\mathrm{P})-1,\\
			M_v(\mathrm{P})-1
			&\le e^{-(v-u)}(M_u(\mathrm{P})-1),
			\qquad v\ge u>0.
		\end{aligned}
	\end{equation}
	Thus, if $M_{u_0}(\mathrm{P})$ is uniformly bounded,
	then so is $M_v(\mathrm{P})$ for every $v\ge u_0$.
	Our results do not require $M_v(\mathrm{P})$ to be
	uniformly bounded for any $v\in(0,u_0)$.
	
	Moreover, \eqref{eq:window} and
	Corollary~\ref{cor:mixing-window} hold without the
	additional assumptions in \cite[Proposition~5]{hks}.
	The examples below illustrate the strict relaxation
	of these assumptions.
\end{remark}
\subsection{Examples}

The general statement becomes particularly transparent
on networks for which the one-particle spectrum and heat
kernel can be computed explicitly.
We illustrate Theorem~\ref{thm:main} with two families
of networks, with particular emphasis on the
vanishing-density regime $k/N\to0$, especially when
$k=N^{\alpha+o(1)}$ with $0<\alpha<1$.
These examples illustrate the relaxation of the assumptions
of \cite[Theorem 1]{hks}, as discussed in the remark
following Theorem~\ref{thm:main}.
Throughout, $m=k\wedge(N-k)\to\infty$, the dimension,
when present, is fixed, and all asymptotics refer to
the normalization $\mathrm{P}_t=e^{t(\mathrm{P}-\mathrm{I})}$ used above.

\medskip
\noindent\textit{A two-block chain with slow inter-block exchange.}
We consider a two-block chain with fast intra-block
mixing and slow inter-block exchange. Let $N$ be even and partition $[N]$ into two blocks
$V_1$ and $V_2$, each of size $N/2$.
Let $\mathrm{H}$ be the averaging kernel within each block,
defined by
\[
\mathrm{H}(x,y):=
\begin{cases}
	\displaystyle\frac{2}{N},
	& x,y\in V_i \text{ for some } i\in\{1,2\},\\[3pt]
	0, & \text{otherwise}.
\end{cases}
\]
Set
\[
p:=\frac1{\log N},\qquad
\mathrm{P}:=(1-p)\mathrm{H}+p\mathrm{K}.
\]
For sufficiently large $N$, the matrix $\mathrm{P}$ is irreducible
and has eigenvalues $1,1-p,0$ with multiplicities
$1,1,N-2$, respectively. Consequently,
\begin{equation}\label{eq:ex-two-block-relax}
	\trel(\mathrm{P})=\frac1p=\log N.
\end{equation}
By symmetry and spectral theorem, for every $u>0$,
\begin{equation}\label{eq:ex-two-block-heat}
	M_u(\mathrm{P})=1+e^{-u}+(N-2)N^{-u}.
\end{equation}
In particular,
\[
M_1(\mathrm{P})\le3,
\qquad
M_v(\mathrm{P})\sim N^{1-v}
\quad\text{for every fixed }0<v<1.
\]
Thus the heat kernel condition \eqref{eq:assumption}
holds with $u_0=1$, whereas the heat kernel condition
of \cite[Theorem 1]{hks} fails.
Theorem~\ref{thm:main} and
Corollary~\ref{cor:mixing-window} therefore yield
the following conclusion.

\begin{corollary}[Cutoff on two-block chains]
	\label{cor:two-block}
	Consider the two-block chain defined above.
	If $m\to\infty$, then for every fixed
	$\varepsilon\in(0,1)$,
	\begin{equation}\label{eq:ex-two-block-cutoff}
		\tmix(\varepsilon)
		=\frac12\log N\log m
		+O_\varepsilon(\log N).
	\end{equation}
	Moreover, for every fixed $\varepsilon\in(0,1/2)$,
	\[
	\tmix(\varepsilon)-\tmix(1-\varepsilon)
	\asymp_\varepsilon\log N.
	\]
	In particular, if $k=\lfloor N^\alpha\rfloor$ with
	fixed $0<\alpha<1$, then
	\[
	\tmix(\varepsilon)
	=\frac{\alpha}{2}(\log N)^2
	+O_{\varepsilon,\alpha}(\log N).
	\]
\end{corollary}

In the latter regime,
\[
\frac{k}{N}\longrightarrow0,
\qquad
\frac{\log k}{\log(N-k)}\longrightarrow\alpha\ne1.
\]
Together with \eqref{eq:ex-two-block-heat}, this shows
that neither the particle-number condition nor the
heat kernel condition of \cite[Theorem 1]{hks} is
satisfied. Corollary~\ref{cor:two-block} thus illustrates
simultaneously the relaxation of both assumptions
in Theorem~\ref{thm:main}.

\medskip
\noindent\textit{Discrete tori.}
Consider simple random walk on the
$d$-dimensional discrete torus of side length $n$,
$V_n:=(\mathbb Z/n\mathbb Z)^d$, with fixed $d\ge1$.
For $n\ge3$, its transition matrix is given by
\begin{equation}\label{eq:ex-torus-kernel}
	\forall x,y\in V_n,\qquad
	\mathrm{P}(x,y):=
	\begin{cases}
		\displaystyle\frac{1}{2d},
		& \text{if } |x-y|_1=1,\\[3pt]
		0, & \text{otherwise},
	\end{cases}
\end{equation}
where $|\cdot|_1$ denotes the periodic $\ell^1$ distance.
Fourier diagonalization gives
\begin{equation}\label{eq:ex-torus-relax}
	\trel(\mathrm{P})=\frac{d}{1-\cos(2\pi/n)}
	=\frac{dn^2}{2\pi^2}+O_d(1).
\end{equation}
Moreover, by translation invariance and separation
of coordinates, for every fixed $u>0$,
\begin{align}
	n^d \mathrm{P}_{u\trel(\mathrm{P})}(0,0)
	&=\left(
	\sum_{j=0}^{n-1}
	\exp\left\{-u\,
	\frac{1-\cos(2\pi j/n)}{1-\cos(2\pi/n)}\right\}
	\right)^d \notag\\[-2pt]
	&\longrightarrow
	\left(\sum_{r\in\mathbb Z}e^{-ur^2}\right)^d
	<\infty.
	\label{eq:ex-torus-heat}
\end{align}
Thus the heat kernel condition \eqref{eq:assumption}
holds. Applying Theorem~\ref{thm:main} and
Corollary~\ref{cor:mixing-window}, and using
$\log m\le d\log n$, we obtain the following
conclusion.

\begin{corollary}[Cutoff on discrete tori]
	\label{cor:torus}
	Fix an integer $d\ge1$ and consider the discrete torus defined above, with $N=n^d$. If $m\to\infty$,
	then for every fixed $\varepsilon\in(0,1)$,
	\begin{equation}\label{eq:ex-torus-cutoff}
		\tmix(\varepsilon)
		=\frac{dn^2}{4\pi^2}\log m
		+O_{\varepsilon,d}(n^2).
	\end{equation}
	Moreover, for every fixed $\varepsilon\in(0,1/2)$,
	\[
	\tmix(\varepsilon)-\tmix(1-\varepsilon)
	\asymp_{\varepsilon,d}n^2.
	\]
	In particular, if $m=N^{\alpha+o(1)}$
	with $0<\alpha\le1$, then
	\[
	\tmix(\varepsilon)\sim
	\frac{\alpha d^2}{4\pi^2}n^2\log n.
	\]
\end{corollary}

In dimension $d=1$, \cref{cor:torus} recovers Lacoin's
results \cite{lacoin2017} on the precise mixing-time
asymptotics and the diffusive order of the cutoff window,
up to the normalization of the jump rates.
In higher dimensions, Hermon and Pymar \cite{hp}
determined the correct order of the mixing time,
while precise first-order asymptotics were subsequently
established in \cite[Corollary~1]{hks} under a stronger
assumption on the number of particles.
More recently, Chen \cite{chen2026} identified the cutoff
profiles in the regime where the particle density is
bounded away from both $0$ and $1$.
Our result establishes the precise mixing-time asymptotics
and the optimal order of the cutoff window throughout
the regime $m\to\infty$.

\section{Proofs}

We begin with the classical particle-hole symmetry
of the exclusion process. Under the map
$A\mapsto A^c$, the $k$-particle exclusion process
is transformed into an $(N-k)$-particle exclusion
process with the same transition rates.
Consequently, throughout the proofs, we may assume
without loss of generality that
\begin{equation}\label{eq:particle-hole}
	1\le k\le N/2.
\end{equation}
More precisely, the complement map carries $\pi_k$ to $\pi_{N-k}$
and gives $\mathrm{d}_k(t)=\mathrm{d}_{N-k}(t)$. In the proof below we therefore
relabel the smaller population as $k$, so that $k=m$.
All final conclusions are expressed in terms of the original $m$.

\subsection{Lower bound}

\begin{proposition}
	\label{prop:lower}
	Let $\mathrm{P}$ be an irreducible symmetric stochastic matrix on $[N]$, with $N\ge2$. For $1\le k\le N/2$, every $u>0$ and
	$\varepsilon\in(0,1)$,
	\begin{equation}\label{eq:lower}
		\tmix(\varepsilon)\ge
		\frac{\trel(\mathrm{P})}{2}
		\log\!\left(
		\frac{(1-\varepsilon)e^{-2u}k}
		{32\varepsilon M^2_u(\mathrm{P})}
		\right).
	\end{equation}
	In particular, under the assumptions of Theorem~\ref{thm:main}, 
	\begin{equation}\label{eq:lowerlim}
		\liminf_{n\to\infty}
		\frac{\tmix(\varepsilon)}{\trel(\mathrm{P})\log k}
		\ge\frac12.
	\end{equation}
\end{proposition}
	\begin{proof}
		We adapt the Wilson-type eigenfunction argument of 
		Hermon--Kozma--Salez~[1, Section~2.1]. We recall the following standard second-moment bound~\cite[Section 2.1]{hks}. For probability 
		measures $\mu,\nu$ on a finite space and any real-valued function $g$ satisfying $\E_\mu[g]\ne\E_\nu[g]$, we have 
		\begin{equation}\label{eq:secondmoment} 
			d_{\TV}(\mu,\nu)\ge 
			\left( 
			1+2\frac{\operatorname{Var}_{\mu}(g) 
				+\operatorname{Var}_{\nu}(g)} 
			{|\E_{\mu}[g]-\E_{\nu}[g]|^2} 
			\right)^{-1}. 
		\end{equation} 
		
		For brevity, write $\gamma:=\gamma(\mathrm{P})$. 
		Let $\phi$ be an eigenvector of $\mathrm{P}$ corresponding to 
		$\lambda_2(\mathrm{P})=1-\gamma$, which means $\mathrm{P}\phi=(1-\gamma)\phi$ , and normalized so that 
		$\|\phi\|_\infty=1$. Thus, for any $t>0$, we have  
		\begin{equation}\label{eigenfunction-identity} 
			\mathrm P_s\phi=e^{-\gamma s}\phi. 
		\end{equation} 
		
		Since $\mathrm{P}$ is symmetric, $\phi$ is orthogonal 
		to the constant eigenvector, so that $\sum_{x=1}^{N}\phi(x)=0$. 
		Following the eigenfunction construction of \cite{hks}, define $f\in L^2(\Om_k)$ by 
		\begin{equation}\label{eq:eigenfunction} 
			f(A):=\sum_{x\in A}\phi(x), 
			\qquad A\in\Om_k. 
		\end{equation} 
		
		Applying \eqref{eq:prelim-generator} with $f$ yields 
		\begin{equation*}
			(\mathcal{L}_{\mathrm{P},k}f)(A) 
			=\sum_{x\in A}((\mathrm{P}\phi)(x)-\phi(x))=-\gamma f(A). 
		\end{equation*}
		Consequently, for every deterministic $A_0\in\Om_k$, and $\mu_t=\mathcal L_{A_0}(\mathcal{S}_t)$, we have 
		\begin{equation}\label{eq:mean} 
			\E_{A_0}[f(\mathcal{S}_t)]=e^{-\gamma t}f(A_0), 
			\qquad \E_{\pi_k}[f]=0. 
		\end{equation}

		The pairwise negative correlation of the occupation 
		indicators of the symmetric exclusion process, as used 
		in \cite[Section 2.1]{hks}, states that 
		\begin{equation*}
			\operatorname{Cov}_{A_0} 
			\bigl(\mathbf1_{\{x\in \mathcal{S}_t\}}, 
			\mathbf1_{\{y\in \mathcal{S}_t\}}\bigr)\le0, 
			\qquad \text{for} \ x\ne y. 
		\end{equation*}
		
		Write $\phi=\phi_+-\phi_-$, where $\phi_+$ and $\phi_-$ 
		are the positive and negative parts of $\phi$, respectively. 
		By the non-positive covariance of the occupation indicators, 
		we obtain 
		\begin{align*}
			\operatorname{Var}_{A_0}\left( 
			\sum_{x\in \mathcal{S}_t}\phi_\pm(x) 
			\right) 
			&\leq 
			\sum_{x=1}^{N}\phi^2_\pm(x)r_t(x). 
		\end{align*}
		
		Using $\operatorname{Var}(X-Y)\le 
		2\operatorname{Var}(X)+2\operatorname{Var}(Y)$ 
		and $\sum_{x\in[N]} r_t(x)=k$, we obtain 
		\begin{align} 
			\operatorname{Var}_{A_0}(f(\mathcal{S}_t)) 
			&\le 2\sum_{x=1}^{N} 
			\bigl(\phi^2_+(x)+\phi^2_-(x)\bigr)r_t(x) 
			\notag\\ 
			&=2\sum_{x=1}^{N}\phi^2(x)r_t(x) 
			\le2k. 
			\label{eq:variance} 
		\end{align} 
		The same estimate holds for the stationary law $\pi_k$ 
		(by stationarity and negative correlation): 
		$\operatorname{Var}_{\pi_k}(f)\le2k$. 
		Applying \eqref{eq:secondmoment} to 
		$\mu=\mu_t$, $\nu=\pi_k$, 
		and using \eqref{eq:mean}--\eqref{eq:variance}, yields 
		\begin{equation}\label{eq:tvbound} 
			d_{\TV}(\mathcal L_{A_0}(\mathcal{S}_t),\pi_k) 
			\ge 
			\left(1+\frac{8ke^{2\gamma t}}{f^2(A_0)}\right)^{-1}. 
		\end{equation}

		We now make explicit the choice of $A_0$ used in 
		the Wilson-type argument of \cite[Section 2.1]{hks}. 
		Since $\sum_{x\in[N]}\phi(x)=0$, after changing $\phi$ to $-\phi$ 
		if necessary, the number $r$ of non-negative coordinates 
		is at least $N/2$ and hence at least $k$. 
		
		List these coordinates in decreasing order, 
		$\phi(x_1)\ge\cdots\ge\phi(x_r)\ge0$, and take 
		$A_0=\{x_1,\ldots,x_k\}$. The average of the 
		largest $k$ entries is at least the average of all 
		$r$ non-negative entries, so 
		\begin{align} 
			f(A_0) 
			&=\sum_{j=1}^{k}\phi(x_j) 
			\ge\frac{k}{r}\sum_{\substack{x\in[N]\\\phi(x)\ge0}}\phi(x)=\frac{k}{2r}\sum_{x=1}^{N}|\phi(x)| 
			\ge\frac{k}{2N}\sum_{x=1}^{N}|\phi(x)|. 
			\label{eq:large} 
		\end{align} 
		
		To bound the last sum from below, set 
		$s:=u\trel(\mathrm{P})$ and choose $i$ with $|\phi(i)|=1$. Then \eqref{eigenfunction-identity} gives 
		\begin{equation}\label{eq:lower-semi-group} 
			e^{-u} 
			=|\mathrm{P}_s\phi(i)| 
			\le\max_{x,y\in[N]}\mathrm{P}_s(x,y)\sum_{z=1}^{N}|\phi(z)|. 
		\end{equation} 
		
		By symmetry, the semi-group property, and 
		Cauchy--Schwartz inequality, 
		\begin{equation}\label{eq:lower-heatkernel} 
			\mathrm{P}_s(x,y) 
			=\sum_{z\in[N]}\mathrm{P}_{s/2}(x,z)\mathrm{P}_{s/2}(y,z) 
			\le\sqrt{\mathrm{P}_s(x,x)\mathrm{P}_s(y,y)} 
			\le\frac{M_u(\mathrm{P})}{N}. 
		\end{equation} 
		
		Combining \eqref{eq:lower-semi-group} and 
		\eqref{eq:lower-heatkernel}, we obtain 
		\[ 
		\frac1N\sum_{x=1}^{N}|\phi(x)| 
		\ge\frac{e^{-u}}{M_u(\mathrm{P})}. 
		\] 
		Substituting this into \eqref{eq:large} yields 
		\begin{equation}\label{eq:large2} 
			f(A_0)\ge\frac{ke^{-u}}{2M_u(\mathrm{P})}. 
		\end{equation}

		At $t=\tmix(\varepsilon)$, the left-hand side of 
		\eqref{eq:tvbound} is at most $\varepsilon$. 
		Rearranging \eqref{eq:tvbound} and using 
		\eqref{eq:large2}, we obtain 
		\[ 
		e^{2\gamma t} 
		\ge\frac{(1-\varepsilon)f^2(A_0)}{8\varepsilon k} 
		\ge\frac{(1-\varepsilon)e^{-2u}k} 
		{32\varepsilon M_u^2(\mathrm{P})}. 
		\] 
		Taking logarithms and using 
		$\gamma^{-1}=\trel(\mathrm{P})$ proves \eqref{eq:lower}. 
		Finally, take $u=u_0$ with the fixed heat kernel bound. 
		Since $1\le M_{u_0}(\mathrm{P})\le C$, 
		\eqref{eq:lower} gives 
		\[ 
		\tmix(\varepsilon) 
		\ge\frac{\trel(\mathrm{P})}{2}\log k 
		-O_{\varepsilon,u_0,C}(\trel(\mathrm{P})). 
		\] 
		Dividing by $\trel(\mathrm{P})\log k$ and using 
		$k\to\infty$ proves \eqref{eq:lowerlim}.
	\end{proof}

\subsection{Upper bound}

The proof of the upper bound relies on the harmonic
decomposition of the exclusion process. Since the
subspaces in this decomposition are mutually orthogonal
and invariant under the exclusion generator, the
$\chi^2$-divergence can be expressed as a sum of the
squared $L^2$-norms of the corresponding projections
of the density, excluding the constant term.
Using the heat kernel bound at a fixed multiple of
the relaxation time, we estimate the norm of each
projection in terms of the number of particles and
the index of the corresponding subspace. We then
establish lower bounds on the eigenvalues of the
exclusion generator restricted to these subspaces
and use them to control the subsequent decay of
the norms. Summing over all the subspaces orthogonal to the constant functions
yields the desired upper bound on the $\chi^2$-divergence
and hence on the total variation distance.
\subsubsection{Harmonic decomposition}
Extending the notation from the introduction to
$0\le k\le N$, we write
\[
\Omega_k=\{A\subseteq[N]:|A|=k\},
\qquad
\pi_k(A)=\binom Nk^{-1},\quad A\in\Omega_k.
\]
Throughout this section, we equip $L^2(\Omega_k)$ with the probability inner product
\begin{equation}
	\langle f,g\rangle_{L^2(\Omega_k)}
	=
	\binom{N}{k}^{-1}
	\sum_{A\in\Omega_k}f(A)g(A).
	\label{eq:prob-inner-product}
\end{equation}

For any finite set $X$, we use the Euclidean inner product
and norm
\[
\langle f,g\rangle_2:=\sum_{x\in X}f(x)g(x),
\qquad
\norm{f}_2^2:=\sum_{x\in X}|f(x)|^2.
\]
This is the normalization used in
\cite[Theorem 2 and (54)--(59)]{hks}. On $\Omega_k$,
the two norms satisfy
\begin{equation}
	\|f\|_{L^2(\Omega_k)}^2
	=
	\binom{N}{k}^{-1}
	\|f\|_2^2.
\label{eq:normal}
\end{equation}

For $1\leq k\leq N$, a function
$f\in L^2(\Omega_{k-1})$ can be lifted to
$L^2(\Omega_k)$ by setting
\[
(U_kf)(A)
:=
\sum_{x\in A}f(A\setminus\{x\}),
\qquad A\in\Omega_k.
\]
Thus, the value of $U_kf$ at a $k$-particle configuration
$A$ is obtained by summing the values of $f$ over all
$(k-1)$-particle configurations contained in $A$.

The adjoint of $U_k$ with respect to the Euclidean
inner products is given by
\[
(U_k^*g)(B)
=
\sum_{x\notin B}g(B\cup\{x\}),
\qquad B\in\Omega_{k-1}.
\]
With respect to the inner products induced by $\pi_{k-1}$ and $\pi_k$,
the corresponding adjoint is instead
\[
U_k^\dagger
=
\frac{k}{N-k+1}U_k^*.
\]

Following \cite{hks}, we retain the notation $U_k^*$ for
the Euclidean adjoint. Unless otherwise specified,
norms on $\Omega_k$ are written as $\norm{\cdot}_{L^2(\Omega_k)}$
when normalized by $\pi_k$, and as $\norm{\cdot}_2$ when
unnormalized.

Since $U_k^\dagger$ is a positive scalar multiple of $U_k^*$, their kernels coincide. By the canonical harmonic construction in
\cite[Theorem 2]{hks}, we know that 
\[L^2(\Omega_k) = \operatorname{Im}(U_k) \oplus \ker(U_k^*).\]

We now recall how the harmonic subspaces are
obtained through this construction. Set
\[
\mathcal{H}_{0,0}
:=
L^2(\Omega_0)
=
\operatorname{span}\{\mathbf{1}\},
\]
and, for $1\leq k \leq N/2$, define
\[
\mathcal{H}_{k,k}
:=
\ker U_k^*.
\]

More generally, for $0\leq\ell\leq k\leq N/2$,
a function $g\in L^2(\Omega_\ell)$ can be lifted
directly to $L^2(\Omega_k)$ by defining
\begin{equation}
	(T_{k,\ell}g)(A)
	:=
	\sum_{\substack{B\subseteq A\\|B|=\ell}}g(B),
	\qquad A\in\Omega_k.
	\label{eq:lift}
\end{equation}

In other words, $T_{k,\ell}g$ is obtained by
summing $g$ over all $\ell$-particle
subconfigurations of $A$. This agrees with
successive lifting through the intermediate
configuration spaces, up to a combinatorial factor.
Indeed, every $\ell$-element subset of $A$
is counted exactly $(k-\ell)!$ times, so
\begin{equation}
	T_{k,\ell}
	=
	\frac{1}{(k-\ell)!}
	U_kU_{k-1}\cdots U_{\ell+1}.
	\label{eq:product}
\end{equation}

When $\ell=k$, the product is interpreted as
the identity, and hence $T_{k,k}=\mathrm{I}$.

The canonical harmonic subspaces of \cite[Theorem 2]{hks} are given by
\[
\mathcal{H}_{k,\ell}
=
T_{k,\ell}\mathcal{H}_{\ell,\ell},
\qquad 0\leq\ell\leq k\leq N/2.
\]
They satisfy \[L^2(\Om_k)=\bigoplus_{\ell=0}^k\mathcal{H}_{k,\ell},\qquad \dim \mathcal{H}_{k,\ell}=\binom N\ell-\binom N{\ell-1},\quad 1\le k\le N/2,\] where $\binom N{-1}=0$.

Since the inner products on each $\Omega_k$ differ only by a positive scalar, the orthogonality of these subspaces is unchanged by the normalization.
For $0\leq\ell\leq k\leq N/2$, let $\Pi_{k,\ell}$
denote the orthogonal projection onto
$\mathcal{H}_{k,\ell}$ in $L^2(\Omega_k)$.
In particular, $\Pi_{k,k}$ is the identity on
$L^2(\Omega_k)$. The orthogonal projections are also unchanged by this scalar normalization.

The following lemma quantifies the effect of the
lifting operator $T_{k,\ell}$ on the probability inner
products and shows that, after normalization,
it is an isometric isomorphism between
$\mathcal{H}_{\ell,\ell}$ and $\mathcal{H}_{k,\ell}$.
\begin{lemma}\label{lem:lift}
Let $0\leq\ell\leq k\leq N/2$. For $g,h\in \mathcal{H}_{\ell,\ell}$, we have 
\[\ip{T_{k,\ell}g}{T_{k,\ell}h}_{L^2(\Om_k)}=a_{N,k,\ell}\ip gh_{L^2(\Om_\ell)},\qquad a_{N,k,\ell}:=\binom k\ell\frac{\binom{N-k}\ell}{\binom{N-\ell}\ell}.\]
Consequently, the normalized lifting operator
\[
a_{N,k,\ell}^{-1/2}T_{k,\ell}
:
\mathcal{H}_{\ell,\ell}\longrightarrow \mathcal{H}_{k,\ell}
\]
is an isometric isomorphism.
\end{lemma}
\begin{proof}
	The case $\ell=k$ is immediate, since
	$T_{k,k}=\mathrm{I}$ and $a_{N,k,k}=1$.
For $0\leq\ell<k\leq N/2$ and $\ell+1\leq j\leq k$,
we apply the identity established by Hermon--Kozma--Salez
\cite[(59)]{hks}, where the adjoint is taken with
respect to the Euclidean inner product,
	\[
	U_j^*U_jv
	=
	(j-\ell)(N-j-\ell+1)v,
	\qquad v\in \mathcal{H}_{j-1,\ell}.
	\]
By the definition of $T_{k,\ell}$, we obtain
\begin{align*}
\norm{T_{k,\ell}g}_2^2=\binom{N-2\ell}{k-\ell}\norm{g}_2^2.
\end{align*}
Applying \eqref{eq:normal} on both $\Omega_\ell$ and $\Omega_k$ yields
\begin{align*}
\norm{T_{k,\ell}g}_{L^2(\Om_k)}^2
&=\binom k\ell\frac{\binom{N-k}\ell}{\binom{N-\ell}\ell}\norm{g}_{L^2(\Om_\ell)}^2.
\end{align*}
The identity for two vectors follows by polarization.
Finally, the canonical harmonic construction gives
\[
T_{k,\ell}\mathcal{H}_{\ell,\ell}=\mathcal{H}_{k,\ell}.
\]
Since $a_{N,k,\ell}>0$ for
$0\leq\ell\leq k\leq N/2$,
the normalized operator
$a_{N,k,\ell}^{-1/2}T_{k,\ell}$
preserves inner products and maps
$\mathcal{H}_{\ell,\ell}$ onto $\mathcal{H}_{k,\ell}$.
It is therefore an isometric isomorphism.
\end{proof}
\begin{lemma}\label{lem:fourier}
Let $0\leq\ell\leq k\leq N/2$, for any probability measure $\mu$ on $\Om_k$, put
\[F:=\frac{d\mu}{d\pi_k},\qquad q_\ell(B):=\mu\{A\in\Om_k:B\subseteq A\},\quad B\in\Om_\ell.\], we obtain 
\begin{equation}\label{eq:fourier}\norm{\Pi_{k,\ell}F}_{L^2(\Om_k)}^2=\frac{\binom N\ell^2}{a_{N,k,\ell}}\norm{\Pi_{\ell,\ell} q_\ell}_{L^2(\Om_\ell)}^2.\end{equation}
Consequently,
\begin{equation}\label{eq:fourier-bound}
	\norm{\Pi_{k,\ell}F}_{L^2(\Om_k)}^2\le\frac{\binom N\ell}{a_{N,k,\ell}}\sum_{B\in\Om_\ell}q_\ell^2(B).
\end{equation}
\end{lemma}
\begin{proof}
Choose an $L^2(\Om_\ell)$-orthonormal basis $g_1,\ldots,g_{d_\ell}$ of $\mathcal{H}_{\ell,\ell}$, where $d_\ell:=\dim \mathcal{H}_{\ell,\ell}$. By Lemma~\ref{lem:lift}, the functions $h_r:=T_{k,\ell}g_r/\sqrt{a_{N,k,\ell}}$ form a $L^2(\Om_k)$-orthonormal basis of $\mathcal{H}_{k,\ell}$. Since $\Pi_{k,\ell}$ is the orthogonal projection onto $\mathcal{H}_{k,\ell}$ in $L^2(\Omega_k)$, for $F=d\mu/d\pi_k$, we have 
\[\norm{\Pi_{k,\ell}F}_{L^2(\Om_k)}^2=\sum_{r=1}^{d_\ell}|\ip F{h_r}_{L^2(\Om_k)}|^2=\frac1{a_{N,k,\ell}}\sum_{r=1}^{d_\ell}|\E_\mu[T_{k,\ell}g_r]|^2.\]
By the definitions of $T_{k,\ell}$ and $q_\ell$, for each $1\le r\le d_\ell$, we have
\begin{align*}
\E_\mu[T_{k,\ell}g_r]&=\sum_{A\in\Om_k}\mu(A)\sum_{\substack{B\subseteq A\\|B|=\ell}}g_r(B)\\
&=\sum_{B\in\Om_\ell}g_r(B)\sum_{\substack{A\in\Om_k\\B\subseteq A}}\mu(A)\\
&=\sum_{B\in\Om_\ell}g_r(B)q_\ell(B)=\binom N\ell\ip{q_\ell}{g_r}_{L^2(\Om_\ell)}.
\end{align*}
Parseval's identity on $\mathcal{H}_{\ell,\ell}$ gives
\[\sum_{r=1}^{d_\ell}|\ip{q_\ell}{g_r}_{L^2(\Om_\ell)}|^2=\norm{\Pi_{\ell,\ell} q_\ell}_{L^2(\Om_\ell)}^2,\]
which proves \eqref{eq:fourier}. Finally, $\Pi_{\ell,\ell}$ is an orthogonal contraction, so
\[\norm{\Pi_{\ell,\ell} q_\ell}_{L^2(\Om_\ell)}^2\le\norm{q_\ell}_{L^2(\Om_\ell)}^2=\binom N\ell^{-1}\sum_{B\in\Om_\ell}q_\ell^2(B).\]
Substitution proves \eqref{eq:fourier-bound}.
\end{proof}
\subsubsection{Factorial bounds on harmonic projections}
\begin{lemma}\label{lem:energy}
Let $\mathrm{P}$ be an irreducible symmetric stochastic
matrix on $[N]$, where $N\ge2$, and let
$1\le k\le N/2$.
For deterministic $\mathcal{S}_0=A_0\in\Om_k$,
write $F_t:=d\mu_t/d\pi_k$.
If $s=u\trel(\mathrm{P})$ for $u>0$, then, uniformly
over deterministic initial configurations
$A_0\in\Omega_k$ and $1\le\ell\le k$,
\[
\norm{\Pi_{k,\ell}F_s}_{L^2(\Om_k)}^2
\le\frac{(2M_u(\mathrm{P})k)^\ell}{\ell!}.
\]	
\end{lemma}
\begin{proof}
 By \eqref{eq:prelim-marginal}, $r_s(x)=\sum_{a\in A_0}\mathrm{P}_s(x,a)$. By symmetry, the semi-group property and the Cauchy--Schwartz inequality, we have
\begin{align*}\mathrm{P}_s(x,a)&=\sum_{z\in[N]}\mathrm{P}_{s/2}(x,z)\mathrm{P}_{s/2}(a,z)\\
&\le\sqrt{\mathrm{P}_s(x,x)\mathrm{P}_s(a,a)}\le M_u(\mathrm{P})/N.
\end{align*}
Summing over the $k$ initial sites $a\in A_0$ yields
\begin{equation}\label{eq:onepoint}r_s(x)\le kM_u(\mathrm{P})/N.\end{equation}
 For $B\in\Om_\ell$ define $q_{\ell,s}(B):=\PP_{A_0}(B\subseteq \mathcal{S}_s)$. The strong Rayleigh preservation theorem of Borcea--Br\"and\'en--Liggett \cite{bbl} implies negative association for exclusion started from a deterministic configuration. Applying negative association successively to disjoint increasing occupancy events yields
\begin{equation}\label{eq:neg}
	q_{\ell,s}(B)=\E_{\mu_s}\left[\prod_{x\in B}\eta_x\right]\le\prod_{x\in B}\E_{\mu_s}[\eta_x]\le(kM_u(\mathrm{P})/N)^\ell.
\end{equation}

Since each configuration contains exactly $\binom k\ell$ subsets
of size $\ell$, we have
\[
\sum_{B\in\Om_\ell}q_{\ell,s}(B)=\binom k\ell.
\]
Bounding only one factor of $q_{\ell,s}^2(B)$ by \eqref{eq:neg},
Lemma~\ref{lem:fourier} gives
\begin{align}\label{eq:bound-intermediate}
\norm{\Pi_{k,\ell}F_s}_{L^2(\Om_k)}^2&\le\frac{\binom N\ell}{a_{N,k,\ell}}
\sum_{B\in\Om_\ell}q_{\ell,s}^2(B)\notag\\
&\le\binom N\ell\frac{\binom{N-\ell}\ell}{\binom{N-k}\ell}
(kM_u(\mathrm{P})/N)^\ell.
\end{align}
For $\ell\le k\le N/2$,
\[
\frac{\binom{N-\ell}\ell}{\binom{N-k}\ell}
=\prod_{j=0}^{\ell-1}\frac{N-\ell-j}{N-k-j}\le2^\ell,
\]
since $2(N-k-j)-(N-\ell-j)=N-2k+\ell-j\ge1$.
Using $\binom N\ell\le N^\ell/\ell!$ in
\eqref{eq:bound-intermediate}, we obtain the desired bound.
\end{proof}

\subsubsection{Spectral lower bounds on harmonic subspaces}
For $1\le\ell\le N/2$, define the Dirichlet form
\[
\mathcal E_{\mathrm{P},\ell}(f,f)
:=-\langle f,\mathcal{L}_{\mathrm{P},\ell}f\rangle_
{L^2(\Omega_\ell)},
\qquad f\in L^2(\Omega_\ell),
\]
and set
\[
\gamma_\ell(\mathrm{P})
:=
\min_{\substack{
		f\in\mathcal{H}_{\ell,\ell}\\
		f\neq0
}}
\frac{\mathcal E_{\mathrm{P},\ell}(f,f)}
{\norm{f}_{L^2(\Omega_\ell)}^2}.
\]
In particular, $\gamma_1(\mathrm{P})=\gamma(\mathrm{P})
=\trel(\mathrm{P})^{-1}$.
By the canonical decomposition \cite{hks},
for $1\le\ell\le k\le N/2$, $\gamma_\ell(\mathrm{P})$
is the smallest eigenvalue of $-\mathcal{L}_{\mathrm{P},k}$
restricted to $\mathcal{H}_{k,\ell}$.

\begin{lemma}\label{lem:concentration}
	Let $\mathrm{P}$ be an irreducible symmetric stochastic
	matrix on $[N]$, where $N\ge2$.
	Suppose that $M_{u_0}(\mathrm{P})\le C$ for some
	$u_0>0$ and $C\ge1$.
	Let $1\le\ell\le N/2$ and let $f$ be a real-valued eigenfunction
	of $-\mathcal{L}_{\mathrm{P},\ell}$ with eigenvalue $\xi$,
	normalized by $\norm{f}_{L^2(\Omega_\ell)}=1$.
	If $\trel(\mathrm{P})\xi\le\ell$, then the probability measure
	$\nu_f(A):=\pi_\ell(A)f^2(A)$ satisfies
	\[
	\frac{\nu_f(A)}{\pi_\ell(A)}
	\le (Ce^{1+u_0})^\ell,
	\qquad A\in\Om_\ell.
	\]
\end{lemma}
\begin{proof}
	Set $s=u_0\trel(\mathrm{P})$ and write
	$\mathrm{P}_t^{(\ell)}:=e^{t\mathcal{L}_{\mathrm{P},\ell}}$
	for the $\ell$-particle exclusion semi-group.
	By the Cauchy--Schwartz
	inequality and the normalization of $f$,
	\begin{align*}
		f^2(A)
		&=e^{s\xi}
		\left(
		\sum_{B\in\Om_\ell}
		\mathrm{P}_{s/2}^{(\ell)}(A,B)f(B)
		\right)^2\\
		&\le e^{s\xi}\binom N\ell
		\sum_{B\in\Om_\ell}
		\left[\mathrm{P}_{s/2}^{(\ell)}(A,B)\right]^2\\
		&=e^{s\xi}\binom N\ell
		\mathrm{P}_s^{(\ell)}(A,A),
	\end{align*}
	where the last equality follows from reversibility
	with respect to $\pi_\ell$ and the semi-group property.
	
	Applying \eqref{eq:onepoint} and \eqref{eq:neg}
	to the $\ell$-particle process started from $A\in \Om_{\ell}$, we obtain
	\[
	\mathrm{P}_s^{(\ell)}(A,A)
	=\PP_A(A\subseteq\mathcal{S}_s)
	\le\prod_{x\in A}\PP_A(x\in\mathcal{S}_s)
	\le(C\ell/N)^\ell.
	\]
	Since $s\xi\le u_0\ell$ and
	$\binom N\ell\le(eN/\ell)^\ell$, it follows that
	\[
	\frac{\nu_f(A)}{\pi_\ell(A)}
	=f^2(A)
	\le e^{u_0\ell}\binom N\ell(C\ell/N)^\ell
	\le(Ce^{1+u_0})^\ell.
	\]
\end{proof}

For $A\in\Omega_\ell$, define
\[
W_{\mathrm{P}}(A)
:=
\sum_{x\in A}
\sum_{y\in A\setminus\{x\}}\mathrm{P}(x,y).
\]
We next bound the expectation of $W_{\mathrm{P}}$
under probability measures on $\Omega_\ell$ whose
densities with respect to $\pi_\ell$ are suitably bounded.

\begin{lemma}\label{lem:occupied-pairs}
	Let $1\le\ell\le N/2$, $H\ge1$, and let $\nu$ be
	a probability measure on $\Om_\ell$ satisfying
	$\nu(A)\le H^\ell\pi_\ell(A)$ for every $A\in\Omega_\ell$.
	Then, uniformly over all symmetric stochastic matrices
	$\mathrm{P}$ on $[N]$,
	\[
	\frac1\ell\E_\nu[W_{\mathrm{P}}]
	\le\frac{2\log H+1}{\log(N/\ell)}.
	\]
\end{lemma}

\begin{proof}
Sample $X_1,\ldots,X_\ell$ uniformly without replacement
from $[N]$, and let $(\mathcal F_i)_{i=0}^{\ell}$ be the
natural filtration of the sampling process, namely,
\[
\mathcal F_i:=\sigma(X_1,\ldots,X_i),
\quad 1\le i\le\ell.
\]
Define
\[
A:=\{X_1,\ldots,X_\ell\},
\qquad
Y_i:=\sum_{j=1}^{i-1}\mathrm P(X_i,X_j),
\quad 1\le i\le\ell.
\]
Then $A$ has law $\pi_\ell$, and $Y_i$ is
$\mathcal F_i$-measurable for each $i$, 
	with $\mathcal F_0$ the trivial $\sigma$-algebra and $Y_1=0$.
By symmetry of $\mathrm{P}$, it is easy to see that 
	\[
	W_{\mathrm{P}}(A)=2\sum_{i=1}^\ell Y_i.
	\]
	The row and column sums of $\mathrm{P}$ give
	$0\le Y_i\le1$ and
	\[
	\E[Y_i\mid\mathcal F_{i-1}]
	=\frac1{N-i+1}\sum_{j=1}^{i-1}
	\sum_{x\in[N]\setminus\{X_1,\ldots,X_{i-1}\}}
	\mathrm{P}(x,X_j)
	\le\frac{i-1}{N-i+1}.
	\]
	
	For $a>0$, convexity gives
	$e^{2ay}\le1+(e^{2a}-1)y$ for $y\in[0,1]$.
	Consequently,
	\[
	\E[e^{2aY_i}\mid\mathcal F_{i-1}]
	\le1+(e^{2a}-1)\E[Y_i\mid\mathcal F_{i-1}]
	\le\exp\left\{(e^{2a}-1)
	\frac{i-1}{N-i+1}\right\}.
	\]
	Conditioning successively on
	$\mathcal F_{\ell-1},\ldots,\mathcal F_0$ yields
	\begin{align*}
		\log\E_{\pi_\ell}[e^{aW_{\mathrm{P}}}]
		&=\log\E\left[e^{2a\sum_{i=1}^\ell Y_i}\right]\\
		&\le(e^{2a}-1)\sum_{i=1}^\ell
		\frac{i-1}{N-i+1}\\
		&\le(e^{2a}-1)
		\frac{\ell(\ell-1)}{2(N-\ell+1)}.
	\end{align*}
	
	By Jensen's inequality and the assumption
	$\nu(A)\le H^\ell\pi_\ell(A)$, we obtain
	\begin{align*}
		a\E_\nu[W_{\mathrm{P}}]
		&\le\log\E_\nu[e^{aW_{\mathrm{P}}}]\\
		&\le\ell\log H+\log\E_{\pi_\ell}[e^{aW_{\mathrm{P}}}]\\
		&\le\ell\log H+(e^{2a}-1)
		\frac{\ell(\ell-1)}{2(N-\ell+1)}.
	\end{align*}
	Taking $a=\frac12\log(N/\ell)>0$, we have
	\[
	(e^{2a}-1)\frac{\ell(\ell-1)}{2(N-\ell+1)}
	=\frac{(N-\ell)(\ell-1)}{2(N-\ell+1)}
	\le\frac{\ell}{2}.
	\]
	Dividing by $a\ell$ gives
	\[
	\frac1\ell\E_\nu[W_{\mathrm{P}}]
	\le\frac{\log H+1/2}{a}
	=\frac{2\log H+1}{\log(N/\ell)}.
	\]
\end{proof}

For $h\in\mathbb R^{[N]}$, define
\[
\mathcal D_{\mathrm{P}}(h)
:=\frac12\sum_{x,y\in[N]}
\mathrm{P}(x,y)(h(x)-h(y))^2.
\]
For $B\subseteq[N]$, set
\[
\mathcal J_{\mathrm{P},B}(h)
:=\sum_{x\notin B}\sum_{y\in B}
\mathrm{P}(x,y)(h(x)-h(y))^2.
\]
By symmetry of $\mathrm{P}$, $\mathcal J_{\mathrm{P},B}(h)$
accounts for the contribution to $\mathcal D_{\mathrm{P}}(h)$
from pairs with exactly one endpoint in $B$. In particular,
\[
0\le\mathcal J_{\mathrm{P},B}(h)
\le\mathcal D_{\mathrm{P}}(h).
\]

\begin{lemma}\label{lem:zero-extension}
 Let $\mathrm{P}$ be an irreducible symmetric stochastic
matrix on $[N]$, where $N\ge2$.
Let $1\le\ell\le N/2$ and $f\in\mathcal{H}_{\ell,\ell}$
with $\norm{f}_{L^2(\Om_\ell)}=1$.
Set $\nu_f(A)=\pi_\ell(A)f^2(A), A\in \Om_{\ell}$.
Then, for every $u>0$,
\[
(1-e^{-u})\ell
\le u\trel(\mathrm{P})\mathcal E_{\mathrm{P},\ell}(f,f)
+\E_{\nu_f}[W_{\mathrm{P}_{u\trel(\mathrm{P})}}].
\]
\end{lemma}

\begin{proof}
	By Hermon--Kozma--Salez \cite[Proposition 3]{hks},
	\begin{equation}\label{eq:comparsion}
		\mathcal E_{\mathrm{P}_t,\ell}(f,f)
		\le t\mathcal E_{\mathrm{P},\ell}(f,f),
		\qquad t\ge0.
	\end{equation}
	The comparison holds with respect to the uniform probability measure $\pi_\ell$
	, since both Dirichlet forms are rescaled by the same factor. No heat kernel bound is required.
	
	For brevity, we write $\mathrm{Q}:=\mathrm{P}_{u\trel(\mathrm{P})}$.
	For each $B\in\Om_{\ell-1}$, define
	\[
	g_B(x):=
	\begin{cases}
		f(B\cup\{x\}),&x\notin B,\\
		0,&x\in B.
	\end{cases}
	\]
	Since $f\in\mathcal{H}_{\ell,\ell}=\ker U_\ell^*$, then 
	\[
	\sum_{x\in[N]}g_B(x)=(U_\ell^*f)(B)=0.
	\]
	Moreover, each $A\in\Om_\ell$ can be written as
	$B\cup\{x\}$ in exactly $\ell$ ways, so
	\[
	\sum_{B\in\Om_{\ell-1}}\sum_{x\in[N]}g_B^2(x)
	=\ell\sum_{A\in\Om_\ell}f^2(A)
	=\ell\binom N\ell.
	\]
	
	Since $\lambda_2(\mathrm{Q})=e^{-u}$ and
	$\sum_{x\in[N]}g_B(x)=0$, we have
	\[
	(1-e^{-u})\sum_{x\in[N]}g_B^2(x)
	\le\mathcal D_{\mathrm{Q}}(g_B).
	\]
	Summing over $B\in\Om_{\ell-1}$ and dividing by
	$\binom N\ell$ gives
	\begin{equation}\label{eq:zero-extension-poincare}
		(1-e^{-u})\ell
		\le\frac1{\binom N\ell}
		\sum_{B\in\Om_{\ell-1}}\mathcal D_{\mathrm{Q}}(g_B).
	\end{equation}
	
	Put $Z:=\ell\binom N\ell$.
	Since $g_B$ vanishes on $B$, subtracting
	$\mathcal J_{\mathrm{Q},B}(g_B)$ from
	$\mathcal D_{\mathrm{Q}}(g_B)$ leaves only the terms
	with $x,y\notin B$. Writing $A=B\cup\{x\}$, we obtain
\begin{equation}\label{eq:zero-extension-energy}
	\begin{aligned}
		&\frac1Z\sum_{B\in\Om_{\ell-1}}
		\bigl(\mathcal D_{\mathrm{Q}}(g_B)
		-\mathcal J_{\mathrm{Q},B}(g_B)\bigr)\\
		&\quad=
		\frac1{2Z}\sum_{A\in\Om_\ell}
		\sum_{x\in A}\sum_{y\notin A}
		\mathrm{Q}(x,y)
		\bigl(f(A)-f((A\setminus\{x\})\cup\{y\})\bigr)^2\\
		&\quad=\frac{\mathcal E_{\mathrm{Q},\ell}(f,f)}{\ell}.
	\end{aligned}
\end{equation}
Similarly, using $g_B(y)=0$ for $y\in B$, we have
\begin{equation}\label{eq:zero-extension-W}
	\begin{aligned}
		\frac1Z\sum_{B\in\Om_{\ell-1}}
		\mathcal J_{\mathrm{Q},B}(g_B)
		&=\frac1Z\sum_{A\in\Om_\ell}f^2(A)W_{\mathrm{Q}}(A)\\
		&=\frac{\E_{\nu_f}[W_{\mathrm{Q}}]}{\ell}.
	\end{aligned}
\end{equation}
	
	Substituting these identities into
	\eqref{eq:zero-extension-poincare} and applying
	\eqref{eq:comparsion} with $t=u\trel(\mathrm{P})$,
	we obtain
	\begin{align*}
		(1-e^{-u})\ell
		&\le\mathcal E_{\mathrm{Q},\ell}(f,f)
		+\E_{\nu_f}[W_{\mathrm{Q}}]\\
		&\le u\trel(\mathrm{P})\mathcal E_{\mathrm{P},\ell}(f,f)
		+\E_{\nu_f}[W_{\mathrm{Q}}],
	\end{align*}
	as required.
\end{proof}
The preceding Dirichlet form comparison reduces the problem
of obtaining a lower bound on $\gamma_\ell(\mathrm{P})$
to estimating
$\E_{\nu_f}[W_{\mathrm{P}_{u\trel(\mathrm{P})}}]$.
We now use the preceding estimates to derive a quantitative
spectral bound.
\begin{lemma}\label{lem:spectral}
	Fix $u_0>0$ and $C\ge1$. There exist
	$C_1=C_1(u_0,C)>0$ and $c=c(u_0,C)\in(0,1)$
	such that, if $M_{u_0}(\mathrm{P})\le C$, then
	\[
	\frac{\trel(\mathrm{P})\gamma_\ell(\mathrm{P})}{\ell}
	\ge\max\left\{c,1-\frac{C_1}{\log(N/\ell)}\right\},
	\qquad 1\le\ell\le N/2.
	\]
	In particular, along any sequence with $N\to\infty$
	satisfying the same heat kernel bound, for any integer
	$1\le a_N\le N/2$ with $a_N=o(N)$,
	\[
	\lim_{N\to\infty}
	\min_{1\le\ell\le a_N}
	\frac{\trel(\mathrm{P})\gamma_\ell(\mathrm{P})}{\ell}=1.
	\]
\end{lemma}

\begin{proof}
	Let $f\in\mathcal{H}_{\ell,\ell}$ be a real-valued eigenfunction of $-\mathcal{L}_{\mathrm{P},\ell}$
	corresponding to $\gamma_\ell(\mathrm{P})$, with
	$\norm{f}_{L^2(\Om_\ell)}=1$, and set
	$\nu_f(A)=\pi_\ell(A)f^2(A)$.
	Since $\mathcal E_{\mathrm{P},\ell}(f,f)
	=\gamma_\ell(\mathrm{P})$,
	Lemma~\ref{lem:zero-extension} gives, for every $u>0$,
	\begin{equation}\label{eq:spectral-general}
		\frac{\trel(\mathrm{P})\gamma_\ell(\mathrm{P})}{\ell}
		\ge\frac{1-e^{-u}}{u}
		-\frac{\E_{\nu_f}[W_{\mathrm{P}_{u\trel(\mathrm{P})}}]}
		{u\ell}.
	\end{equation}
	
	We first prove the bound involving $\log(N/\ell)$. Since $1-e^{-u}<u$ when $u>0$,
	it suffices to consider
	$\trel(\mathrm{P})\gamma_\ell(\mathrm{P})\le\ell$.
	 Lemma~\ref{lem:concentration} gives 
	$\nu_f\le(Ce^{1+u_0})^\ell\pi_\ell$.
	Set
	\[
	R:=\log(N/\ell),\qquad
	\mathrm{Q}:=\mathrm{P}_{\trel(\mathrm{P})/R},
	\qquad
	\kappa:=2\log C+3+2u_0.
	\]
	Applying Lemma~\ref{lem:occupied-pairs} to $\mathrm{Q}$, we obtain
	\[
	\frac1\ell\E_{\nu_f}[W_{\mathrm{Q}}]
	\le\frac{\kappa}{R}.
	\]
	Recall the functions $g_B$ and the normalization
	$Z=\ell\binom N\ell$ from the proof of
	Lemma~\ref{lem:zero-extension}.
	By the identities \eqref{eq:zero-extension-energy} and \eqref{eq:zero-extension-W} established in Lemma~\ref{lem:zero-extension} and
	\eqref{eq:comparsion}, we obtain
	\begin{align*}
		\frac1Z\sum_{B\in\Om_{\ell-1}}\mathcal D_{\mathrm{Q}}(g_B)
		&=\frac{\mathcal E_{\mathrm{Q},\ell}(f,f)
			+\E_{\nu_f}[W_{\mathrm{Q}}]}{\ell}\\
		&\le\frac{1+\kappa}{R}.
	\end{align*}

	Let $\mathsf{S}_{\mathrm{low}}$ be the spectral projection
	of $\trel(\mathrm{P})(\mathrm{I}-\mathrm{P})$
	onto $[0,R/(2u_0)]$, and write
	\[
	g_B=p_B+h_B,\qquad
	p_B:=\mathsf{S}_{\mathrm{low}}g_B,\qquad
	h_B:=(\mathrm{I}-\mathsf{S}_{\mathrm{low}})g_B.
	\]
Since $\mathrm{Q}
=e^{-\trel(\mathrm{P})(\mathrm{I}-\mathrm{P})/R}$,
the spectral theorem gives
	\begin{equation}\label{eq:decomposition on D}
	\mathcal D_{\mathrm{Q}}(g_B)
	=\mathcal D_{\mathrm{Q}}(p_B)
	+\mathcal D_{\mathrm{Q}}(h_B),
	\qquad
	\mathcal D_{\mathrm{Q}}(h_B)
	\ge\beta_0\norm{h_B}_2^2,
\end{equation}
	where $\beta_0:=1-e^{-1/(2u_0)}>0$.
	Consequently,
	\begin{equation}\label{eq:spectral-low-mass}
		\frac1Z\sum_{B\in\Om_{\ell-1}}\norm{p_B}_2^2
		=1-\frac1Z\sum_{B\in\Om_{\ell-1}}\norm{h_B}_2^2
		\ge1-\frac{1+\kappa}{\beta_0R}.
	\end{equation}
	
	By the spectral theorem, we have 
	$\mathsf{S}_{\mathrm{low}}
	\preceq e^{R/2}\mathrm{P}_{u_0\trel(\mathrm{P})}$,
	which means $e^{R/2}\mathrm{P}_{u_0\trel(\mathrm{P})}-\mathsf{S}_{\mathrm{low}}$ is positive semidefinite.
	Since $\mathsf{S}_{\mathrm{low}}$ is an orthogonal projection,
	Cauchy--Schwartz inequality and the heat kernel assumption yield
	\[
	|p_B(x)|^2
	\le\mathsf{S}_{\mathrm{low}}(x,x)\norm{g_B}_2^2
	\le\frac{Ce^{R/2}}N\norm{g_B}_2^2.
	\]
	Thus, using the column sums of $\mathrm{Q}$
	and $\ell/N=e^{-R}$ lead to 
	\[
	\mathcal J_{\mathrm{Q},B}(p_B)
	\le4\ell\norm{p_B}_\infty^2
	\le4Ce^{-R/2}\norm{g_B}_2^2.
	\]
	Moreover, since $\mathrm{Q}$ is positive semidefinite,
	\[
	\mathcal J_{\mathrm{Q},B}(h_B)
	\le\mathcal D_{\mathrm{Q}}(h_B)
	\le\norm{h_B}_2^2
	\le\norm{g_B}_2^2.
	\]
	 Cauchy--Schwartz inequality gives 
	\begin{align*}
		\mathcal J_{\mathrm{Q},B}(g_B)
		&\le
		\left(
		\sqrt{\mathcal J_{\mathrm{Q},B}(p_B)}
		+\sqrt{\mathcal J_{\mathrm{Q},B}(h_B)}
		\right)^2\\
		&\le\mathcal D_{\mathrm{Q}}(h_B)
		+C_2e^{-R/4}\norm{g_B}_2^2,
	\end{align*}
	where $C_2:=4C+4\sqrt C$.
	
	Since $g_B$ is orthogonal to the constants and
	$\mathsf{S}_{\mathrm{low}}\mathbf{1}=\mathbf{1}$,
	the same holds for $p_B$.
	The one-particle Poincar\'e inequality therefore gives
	\[
	\mathcal D_{\mathrm{Q}}(p_B)
	\ge(1-e^{-1/R})\norm{p_B}_2^2.
	\]
	Combining this with the preceding estimates and
	\eqref{eq:decomposition on D}, we obtain
	\[
	\mathcal D_{\mathrm{Q}}(g_B)
	-\mathcal J_{\mathrm{Q},B}(g_B)
	\ge(1-e^{-1/R})\norm{p_B}_2^2
	-C_2e^{-R/4}\norm{g_B}_2^2.
	\]
	Summing over $B\in\Om_{\ell-1}$, dividing by $Z$,
	and using \eqref{eq:spectral-low-mass} gives
	\[
	\frac{\mathcal E_{\mathrm{Q},\ell}(f,f)}{\ell}
	\ge(1-e^{-1/R})
	\left(1-\frac{1+\kappa}{\beta_0R}\right)
	-C_2e^{-R/4}.
	\]
	By \eqref{eq:comparsion}, it is easy to check that
	$\mathcal E_{\mathrm{Q},\ell}(f,f)
	\le\trel(\mathrm{P})\gamma_\ell(\mathrm{P})/R$.
	Hence
	\[
	\frac{\trel(\mathrm{P})\gamma_\ell(\mathrm{P})}{\ell}
	\ge R(1-e^{-1/R})
	\left(1-\frac{1+\kappa}{\beta_0R}\right)
	-C_2Re^{-R/4}.
	\]
	For $R\ge(1+\kappa)/\beta_0$, using
	$R(1-e^{-1/R})\ge1-1/(2R)$ and
	$\sup_{R>0}R^2e^{-R/4}=64/e^2$, we obtain
	\[
	\frac{\trel(\mathrm{P})\gamma_\ell(\mathrm{P})}{\ell}
	\ge1-\frac{C_1}{R},
	\qquad
	C_1:=\frac12+\frac{1+\kappa}{\beta_0}
	+\frac{64C_2}{e^2}.
	\]
	For $R<(1+\kappa)/\beta_0$, the same bound holds
	trivially since $C_1>R$.
	
	We next prove a lower bound uniform in $\ell$.
	Setting $u_*:=u_0+\log(4C)$ and using \eqref{eq:heat-decay} give
	\[
	M_{u_*}(\mathrm{P})-1
	\le e^{-(u_*-u_0)}(C-1)
	\le\frac14.
	\]
	Consequently,
	\[
	\max_{x,y\in[N]}
	\mathrm{P}_{u_*\trel(\mathrm{P})}(x,y)
	\le\frac{5}{4N}.
	\]
	Since $\ell\le N/2$, for every $A\in\Om_\ell$, we have
	\[
	W_{\mathrm{P}_{u_*\trel(\mathrm{P})}}(A)
	\le\frac{5\ell(\ell-1)}{4N}
	\le\frac58\ell.
	\]
	Using $e^{-u_*}\le1/4$ and applying
	\eqref{eq:spectral-general} with $u=u_*$, we obtain
	\[
	\frac{\trel(\mathrm{P})\gamma_\ell(\mathrm{P})}{\ell}
	\ge\frac{1-e^{-u_*}-5/8}{u_*}
	\ge\frac1{8u_*}.
	\]
	Taking $c:=1/(8u_*)\in(0,1)$ and combining the two
	bounds proves the first assertion.
	
	Finally, since $\gamma_1(\mathrm{P})
	=\trel(\mathrm{P})^{-1}$, then we have
	\[
	1-\frac{C_1}{\log(N/a_N)}
	\le
	\min_{1\le\ell\le a_N}
	\frac{\trel(\mathrm{P})\gamma_\ell(\mathrm{P})}{\ell}
	\le1.
	\]
	The conclusion follows from $a_N=o(N)$.
\end{proof}

\subsubsection{Completion of the proofs of Theorem~\ref{thm:main} and Theorem~\ref{thm:chi-cutoff}}

Lemma~\ref{lem:energy} provides upper bounds on the
squared $L^2$-norms of the projections of the density,
while Lemma~\ref{lem:spectral} controls the rate at
which these norms decay under the exclusion semi-group.
Combining these estimates and summing over all
nonconstant subspaces, we obtain the following upper
bound on the $\chi^2$-divergence, which will be used
to complete the proofs of
Theorems~\ref{thm:main} and~\ref{thm:chi-cutoff}.
\begin{lemma}\label{lem:window-L2}
	Under the hypotheses of Theorem~\ref{thm:main},
	suppose that for some fixed $u_0>0$ and $C\ge1$,
	we have $M_{u_0}(\mathrm{P})\le C$ for all
	sufficiently large $n$.
	Write $t_c:=\frac{\trel(\mathrm{P})}{2}\log m$.
	Then, for every fixed $a\in\mathbb R$,
	\begin{equation}\label{eq:chi-window-bound}
		\limsup_{n\to\infty}
		d_{\chi^2,k}(t_c-a\trel(\mathrm{P}))
		\le\exp(C_*e^{2a})-1,
	\end{equation}
	where
	\[
	C_*:=2C\exp\left(2u_0+\frac{2C_1}{c}\right),
	\]
	with $C_1,c$ as in Lemma~\ref{lem:spectral}.
\end{lemma}

\begin{proof}
	Retain the notation $\mu_t,F_t$ from
	Lemma~\ref{lem:energy} and set $s=u_0\trel(\mathrm{P})$.
	Since $\mathcal L_{\mathrm{P},k}$ is
	self-adjoint in $L^2(\Omega_k)$, we obtain
	$F_{s+t}=e^{t\mathcal{L}_{\mathrm{P},k}}F_s$.
Using $\Pi_{k,0}F_s=1$, we write
\[
F_s-1=\sum_{\ell=1}^k\Pi_{k,\ell}F_s.
\]
Since the subspaces $\mathcal H_{k,\ell}$ are
mutually orthogonal and invariant under
$\mathcal L_{\mathrm{P},k}$, it follows that
\begin{align}
	\chi^2(\mu_{s+t}\|\pi_k)
	&=\norm{e^{t\mathcal L_{\mathrm{P},k}}
		(F_s-1)}_{L^2(\Omega_k)}^2\notag\\
	&=\sum_{\ell=1}^k
	\norm{e^{t\mathcal L_{\mathrm{P},k}}
		\Pi_{k,\ell}F_s}_{L^2(\Omega_k)}^2\\
	&\le\sum_{\ell=1}^k
	e^{-2\gamma_\ell(\mathrm{P})t}
	\norm{\Pi_{k,\ell}F_s}_{L^2(\Om_k)}^2.
	\label{eq:chi-sum}
\end{align}
	Applying Lemma~\ref{lem:energy} and maximizing over
	all initial configurations, we obtain
	\[
	d_{\chi^2,k}(s+t)
	\le\sum_{\ell=1}^k
	\frac{(2Ck)^\ell}{\ell!}
	e^{-2\gamma_\ell(\mathrm{P})t}.
	\]
	
Set
\[
\ell_*:=\lfloor k^{1-c/2}\rfloor,\qquad
\rho_N:=\frac{2C_1}{c\log N},
\qquad
t_*:=t_c-(a+u_0)\trel(\mathrm{P}).
\]
Since $k\to\infty$, we have $t_*>0$ for all
sufficiently large $n$.

For $1\le\ell\le\ell_*$, since
$\ell\le N^{1-c/2}$, Lemma~\ref{lem:spectral} gives
\[
\frac{\trel(\mathrm{P})\gamma_\ell(\mathrm{P})}{\ell}
\ge1-\frac{C_1}{\log(N/\ell)}
\ge1-\rho_N.
\]
Using $\rho_N\log k\le2C_1/c$, we obtain
\begin{equation}\label{eq:low-level-sum}
	\begin{aligned}
		\sum_{\ell=1}^{\ell_*}
		\frac{(2Ck)^\ell}{\ell!}
		e^{-2\gamma_\ell(\mathrm{P})t_*}
		&\le\sum_{\ell=1}^{\ell_*}
		\frac{\left(
			2Ce^{\rho_N\log k+2(1-\rho_N)(a+u_0)}
			\right)^\ell}{\ell!}\\
		&\le\exp\left(
		2Ce^{2C_1/c+2(1-\rho_N)(a+u_0)}
		\right)-1.
	\end{aligned}
\end{equation}

For $\ell_*<\ell\le k$, Lemma~\ref{lem:spectral}
gives $\trel(\mathrm{P})\gamma_\ell(\mathrm{P})\ge c\ell$.
Since $\ell!\ge(\ell/e)^\ell$ and
$\ell>k^{1-c/2}$,
\[
\frac{(2Ck)^\ell}{\ell!}
e^{-2\gamma_\ell(\mathrm{P})t_*}
\le
\left(
\frac{2eCe^{2c(a+u_0)}k^{1-c}}{\ell}
\right)^\ell
\le
\left(2eCe^{2c(a+u_0)}k^{-c/2}\right)^\ell.
\]
Consequently,
\begin{equation}\label{eq:high-level-sum}
	\sum_{\ell=\ell_*+1}^k
	\frac{(2Ck)^\ell}{\ell!}
	e^{-2\gamma_\ell(\mathrm{P})t_*}
	\le
	\sum_{\ell=\ell_*+1}^{\infty}
	\left(2eCe^{2c(a+u_0)}k^{-c/2}\right)^\ell
	=o(1).
\end{equation}
Combining \eqref{eq:low-level-sum} and
\eqref{eq:high-level-sum}, and using $\rho_N\to0$
and $s+t_*=t_c-a\trel(\mathrm{P})$,
proves \eqref{eq:chi-window-bound}.
\end{proof}

\begin{proof}[Proof of Theorem~\ref{thm:main}]
	The lower bound follows from Proposition~\ref{prop:lower}.
	For any fixed $\varepsilon\in(0,1)$, choose
	$a=a(\varepsilon,u_0,C)<0$ such that
	$\exp(C_*e^{2a})-1<4\varepsilon^2$.
	By Lemma~\ref{lem:window-L2} and
	\[
	d_k(t)\le\frac12\sqrt{d_{\chi^2,k}(t)},
	\]
	we have, for all sufficiently large $n$,
	\[
	\tmix(\varepsilon)
	\le t_c-a\trel(\mathrm{P})
	=t_c+O_{\varepsilon,u_0,C}(\trel(\mathrm{P})).
	\]
	Combining this with Proposition~\ref{prop:lower}
	and using particle-hole symmetry yields
	\[
	\tmix(\varepsilon)
	=\frac{\trel(\mathrm{P})}{2}\log m
	+O_{\varepsilon,u_0,C}(\trel(\mathrm{P})),
	\]
	which proves \eqref{eq:window}.
	Since $m\to\infty$, \eqref{eq:main} follows.
\end{proof}

\begin{proof}[Proof of Theorem~\ref{thm:chi-cutoff}]
	Let $f$ and $A_0$ be as in the proof of
	Proposition~\ref{prop:lower}.
	By Cauchy--Schwartz inequality and \eqref{eq:mean},
	\eqref{eq:variance}, \eqref{eq:large2}, with $u=u_0$,
	\begin{align*}
		d_{\chi^2,k}(t)
		&\ge
		\frac{|\E_{\pi_k}[(F_t-1)f]|^2}
		{\operatorname{Var}_{\pi_k}(f)}\\
		&=\frac{e^{-2t/\trel(\mathrm{P})}f^2(A_0)}
		{\operatorname{Var}_{\pi_k}(f)}\\
		&\ge\frac{e^{-2u_0}}{8C^2}
		k e^{-2t/\trel(\mathrm{P})}.
	\end{align*}
	Consequently, for every fixed $\varepsilon>0$,
	\[
	\tmix^{\chi^2}(\varepsilon)
	\ge t_c+\frac{\trel(\mathrm{P})}{2}
	\log\left(\frac{e^{-2u_0}}{8C^2\varepsilon}\right).
	\]
	On the other hand, choosing $a<0$ such that
	$\exp(C_*e^{2a})-1 < \varepsilon$,
	Lemma~\ref{lem:window-L2} gives
	\[
	\tmix^{\chi^2}(\varepsilon)
	\le t_c-a\trel(\mathrm{P}).
	\]
	Hence
	\[
	\tmix^{\chi^2}(\varepsilon)
	=t_c+O_{\varepsilon,u_0,C}(\trel(\mathrm{P})).
	\]
	Since $\trel(\mathrm{P})=o(t_c)$, the asserted
	mixing-time asymptotics and cutoff follow by monotonicity.
\end{proof}

\subsection{Mixing window}
\begin{proof}
	Fix $\varepsilon\in(0,1/2)$.
By \eqref{eq:window},
there exists $a_0=a_0(\varepsilon,u_0,C)>0$ such that
\[
\frac{\trel(\mathrm{P})}{2}\log m-a_0\trel(\mathrm{P})
\le\tmix(1-\varepsilon)
\le\tmix(\varepsilon)
\le\frac{\trel(\mathrm{P})}{2}\log m+a_0\trel(\mathrm{P})
\]
for all sufficiently large $n$.

Set
\[
t_0:=\frac{\trel(\mathrm{P})}{2}\log m
-(a_0+1)\trel(\mathrm{P}).
\]
By Lemma~\ref{lem:window-L2}, there exists
$\mathcal C_{a_0}=\mathcal C_{a_0}(u_0,C)>0$
such that, for all sufficiently large $n$,
\[
\max_{A_0\in\Om_k}
\norm{F_{t_0}-1}_{L^2(\Om_k)}
\le\mathcal C_{a_0}.
\]

For $r\ge t_0+\trel(\mathrm{P})$ and $h\ge0$,
we have
\[
F_{r+h}-F_r
=(e^{h\mathcal L_{\mathrm{P},k}}-\mathrm I)
e^{(r-t_0)\mathcal L_{\mathrm{P},k}}(F_{t_0}-1).
\]
Let $\lambda$ denote a generic eigenvalue of
$-\mathcal{L}_{\mathrm{P},k}$. Since
$-\mathcal{L}_{\mathrm{P},k}$ is self-adjoint and positive
semidefinite, all such eigenvalues are non-negative, we have
\begin{equation}\label{eq:window-semi-group}
	\begin{aligned}
		\max_{A_0\in\Om_k}
		\norm{F_{r+h}-F_r}_{L^2(\Om_k)}
		&\le\mathcal C_{a_0}
		\sup_{\lambda\ge0}
		e^{-\lambda\trel(\mathrm{P})}(1-e^{-\lambda h})\\
		&\le\mathcal C_{a_0}h
		\sup_{\lambda\ge0}
		\lambda e^{-\lambda\trel(\mathrm{P})}\\
		&=\frac{\mathcal C_{a_0}h}{e\trel(\mathrm{P})}.
	\end{aligned}
\end{equation}
By the reverse triangle inequality and Cauchy--Schwartz inequality, we get 
\[
0\le d_k(r)-d_k(r+h)
\le\frac12\max_{A_0\in\Om_k}
\norm{F_{r+h}-F_r}_{L^2(\Om_k)}
\le\frac{\mathcal C_{a_0}h}{2e\trel(\mathrm{P})}.
\]

By continuity of $d_k$, taking
$r=\tmix(1-\varepsilon)$ and
$h=\tmix(\varepsilon)-\tmix(1-\varepsilon)$ gives
\[
\frac{2e(1-2\varepsilon)}{\mathcal C_{a_0}}
\trel(\mathrm{P})
\le\tmix(\varepsilon)-\tmix(1-\varepsilon)
\le2a_0\trel(\mathrm{P}).
\]

The same argument applies to the $\chi^2$ mixing window,
using Theorem~\ref{thm:chi-cutoff} in place of
\eqref{eq:window} and the inequality
\[
0\le\sqrt{d_{\chi^2,k}(r)}
-\sqrt{d_{\chi^2,k}(r+h)}
\le\max_{A_0\in\Om_k}
\norm{F_{r+h}-F_r}_{L^2(\Om_k)}.
\]
This completes the proof.
\end{proof}

\end{document}